\documentclass[10pt]{amsart}
\usepackage{amsmath}
\usepackage{amssymb}
\usepackage{amsfonts}
\usepackage{amsthm}
\usepackage{enumerate}
\usepackage[all]{xy}
\usepackage[utf8]{inputenc}
\usepackage{graphicx}
\usepackage{latexsym}
\usepackage{accents}
\usepackage{mathdots}
\usepackage{mathrsfs}
\usepackage{color}
\usepackage{cite}

\input xy
\usepackage{tikz}
\usetikzlibrary{arrows}
\usetikzlibrary{decorations,arrows}
\usetikzlibrary{decorations.markings}
\usetikzlibrary{arrows.meta, bending}
\usetikzlibrary{positioning}

\makeatletter
    \newtheoremstyle{definition}
        {5pt}
        {3pt}
        {}
        {0pt}
        {\scshape}
        {.}
        {5pt}
        {\thmname{#1} \thmnumber{#2} \thmnote{[#3]}} 

\newtheoremstyle{theorems}
        {5pt}
        {3pt}
        {\itshape}
        {0pt}
        {\scshape}
        {.}
        {5pt}
        {\thmname{#1} \thmnumber{#2}\thmnote{[#3]}} 

\swapnumbers \theoremstyle{theorems}

\newtheorem{Theo}{Theorem}[section]
\newtheorem{Prop}[Theo]{Proposition}
\newtheorem{Cor}[Theo]{Corollary}
\newtheorem{Lemma}[Theo]{Lemma}

\newtheorem{Prop(BG)}[Theo]{Proposition (Bongartz-Gabriel)}
\newtheorem{Lemma(Asashiba)}[Theo]{Lemma(Asashiba)}
\newtheorem{Lemma(Gab)}[Theo]{Lemma(Gabriel)}
\newtheorem{Theo(Mil)}[Theo]{Theorem (Milicic)}

\theoremstyle{definition}
\newtheorem{Defn}[Theo]{Definition}

\newtheorem{Defn(Asashiba)}[Theo]{Definition (Asashiba)}
\newtheorem{Remark}[Theo]{Remark}
\newtheorem{Exam}[Theo]{Example}

\newcommand{\cA}{\mathcal{A}}
\newcommand{\cB}{\mathcal{B}}
\newcommand{\cC}{\mathcal{C}}
\newcommand{\cP}{\mathcal{P}}
\newcommand{\cI}{\mathcal{I}}

\newcommand{\sC}{\mathscr{C}}
\newcommand{\sD}{\mathscr{D}}

\newcommand{\Hom}{{\rm Hom}}

\newcommand{\Ext}{{\rm Ext}}

\newcommand{\Ab}{{\rm Ab}}

\newcommand{\Add}{{\rm Add}}
\newcommand{\Ker}{{\rm Ker}}

\newcommand{\op}{{\rm op}}

\def\Mod{\hbox{{\rm Mod}{\hskip 0.3pt}}}

\begin{document}

\title[Eilenberg--Watts theorems]{Eilenberg--Watts Theorems for Abelian Categories}

\author[Z. Lin]{Zetao Lin}

\author[B. Zhu]{Bin Zhu}



\thanks{The work was supported by National Natural Science Foundation of China (Grants No.12371034).}

\address{\small Zetao Lin \\ Department of Mathematical Sciences, Tsinghua University, 100084, Beijing, P. R. China.}
\email{zetao.lin@foxmail.com}

\address{\small Bin Zhu \\ Department of Mathematical Sciences, Tsinghua University, 100084, Beijing, P. R. China.}
\email{zhu-b@mail.tsinghua.edu.cn}

\begin{abstract}
We establish an Eilenberg--Watts type representability theorem and its dual for abelian categories. We first prove that a contravariant additive functor from a cocomplete abelian category with a projective generator to the category of abelian groups is representable if and only if it is left exact and sends coproducts to products. Dually, we obtain the corresponding result for covariant functors on complete abelian categories with an injective cogenerator. We further show that locally finitely presented Grothendieck categories satisfy both Eilenberg--Watts theorems. Our proofs combine restricted Yoneda functors with a telescope construction inspired by the approaches to Brown representability for triangulated categories. As applications, we construct Nakayama functors on compact projective objects and derive Auslander--Reiten duality formulas.
\end{abstract}
\maketitle

\section*{Introduction}

The classical Eilenberg--Watts theorem characterizes
representable contravariant functors on module categories.
More precisely, for rings $R$ with identity, a additive functor
$
F\colon(\Mod R)^{\op}\to\Ab
$
is representable if and only if it is left exact and sends coproducts
to products. In this case, $F(R)$ carries a canonical right
$R$-module structure, and there is a natural isomorphism
$
F(-)\cong\Hom_{R}(-,F(R));
$
see \cite[Theorem~3.36]{RJ-ho}. The Eilenberg–Watts theorem plays a central role far beyond its origin in Morita theory, where it identifies tensor-product equivalences between module categories. Geometric and homotopical generalizations formulate cocontinuous functors via kernel sheaves on product schemes \cite{Nyman-EW} and derived tensor products in ring spectra \cite{Hovey-EW}. In tensor category theory, Eilenberg–Watts calculus connects exact functor categories with Deligne products, underpinning Serre and Nakayama duality as well as Radford’s $S^4$-theorem \cite{FSS-EW,FSS-module-EW}. 

The purpose of this paper is to establish analogous representability
results beyond module categories and to apply them to
Auslander--Reiten duality. Our method differs from the classical
module-theoretic proof of the Eilenberg--Watts theorem: instead of
using presentations by free modules, we employ restricted Yoneda
functors, coherent functors, and a telescope construction inspired by
the approaches to Brown representability.

Our starting point is Krause's coherent functor approach to Brown
representability for triangulated categories \cite{HKBC}. In contrast
to the usual compact-generation approach, Krause's theorem does not
require the chosen generators to be compact. Neeman observed
\cite[Remark~1.4]{NA-R} that Krause's result appears formally more
general than his earlier representability theorems
\cite[Theorems~8.3.3 and~8.6.1]{NA-tri}, although no example was known
of a category satisfying Krause's hypotheses other than a
well-generated triangulated category or the opposite category of a compactly
generated one.

This distinction becomes concrete in the abelian setting, since a
projective generator of a cocomplete abelian category need not be
compact. For example, $\Ab^{\op}$ is cocomplete and
$\mathbb Q/\mathbb Z$ is a projective generator, but it is not
compact. Motivated by Krause's method, we establish an abelian analogue and
its dual without imposing any compactness-type condition on either
the projective generator or the injective cogenerator.

\begin{Theo}
The following statements hold. \begin{enumerate}[$(1)$]
\item Let $\cA$ be a cocomplete abelian category with a projective
generator. An additive functor
$
F\colon\cA^{\op}\to\Ab
$
is representable if and only if it is left exact and sends
coproducts to products. 

\item Let $\cA$ be a complete abelian category with an injective
cogenerator. An additive functor
$
G\colon\cA\to\Ab
$
is representable if and only if it is left exact and preserves products.

\end{enumerate}
\end{Theo} 
\noindent We refer to Theorems~\ref{p-Hom} and~\ref{i-Hom} for the proofs.
These representability results also yield adjoint functor criteria
for right and left exact functors.


We next seek a natural class of abelian categories for which both
Brown representability and its dual hold. Since a set of finitely
presented generators need not consist of projective objects, the
preceding result does not apply directly to locally finitely
presented Grothendieck categories. We show, nevertheless, that these
categories provide the desired class. Our key Proposition~\ref{A-cri} provides the exactness property
needed to adapt the telescope method of \cite[Section~8.3]{NA-tri}
to the abelian setting. This property allows us to control the
construction without imposing projectivity on the generators. Freyd's Special
Adjoint Functor Theorem then gives the full contravariant
representability theorem (Theorem~\ref{fp-Hom}). The dual statement
follows from Theorem~\ref{i-Hom}, since every Grothendieck category is
complete and admits an injective cogenerator. 
\begin{Theo}
Let $\cA$ be a locally finitely presented Grothendieck abelian category. Then the following statements hold.
\begin{enumerate}[$(1)$]
\item An additive functor
$F\colon\cA^{\op}\to\Ab$
is representable if and only if it is left exact and sends
coproducts to products. 
\item An additive functor
$G\colon\cA\to\Ab$ is representable if and only if it is left exact and preserves products. 
\end{enumerate}
\end{Theo}

Finally, we apply these representability theorems to dual
Hom-functors using the character duality
$D=\Hom_{\mathbb Z}(-,\mathbb Q/\mathbb Z)$. For a cocomplete
abelian category with a projective generator, we construct a
Nakayama functor on compact projective objects and characterize
when it is an equivalence onto its essential image. Combined with
the Nakayama-duality formalism of \cite{LL26}, this yields
Auslander--Reiten formulas for objects admitting presentations by
compact projectives (Theorem~\ref{AR-formu}). We also extend the
Nakayama functor to bounded complexes and obtain a derived duality
by applying \cite[Proposition~5.7]{LN-tri}
(Theorem~\ref{derived-Naka}).

The paper is organized as follows.  Section~1 fixes notation and
recalls the required finiteness conditions.  Sections~2 and~3 prove
the two Eilenberg--Watts type representability theorems in the
presence of a projective generator or an injective cogenerator.
Section~4 treats locally finitely presented Grothendieck categories.
Section~5 develops the applications to Nakayama functors and
Auslander--Reiten duality.

\section{Preliminaries}

Throughout this paper, all limits, colimits, products, and coproducts
are understood to be small. Morphisms are composed from right to
left, and all functors between additive categories are assumed to be
additive.

Let $\sC$ be an additive category. We call $\sC$ \emph{complete}
(respectively, \emph{cocomplete}) if it admits all limits
(respectively, all colimits). Equivalently, $\sC$ is complete
if and only if it admits all products and kernels of all
morphisms, while $\sC$ is cocomplete if and only if it admits all coproducts and cokernels of all morphisms; see
\cite[p343]{HKHK}. 

For an object $X\in\sC$, we denote by ${\rm add} X$ the full subcategory
consisting of all direct summands of finite coproducts of copies of
$X$, and by $\Add X$ the full subcategory consisting of all direct
summands of coproducts of copies of $X$.

\subsection{Compact objects and finitely presented objects}

\begin{Defn}

Let $\mathscr{C}$ be an additive category. 
\begin{enumerate}[$(1)$]

\item Suppose that $\mathscr C$ admits coproducts. An object
$X\in\mathscr C$ is \emph{compact} if, for every family
$(X_\lambda)_{\lambda\in\Lambda}$, the canonical morphism
$$
\Phi_X\colon\coprod_{\lambda\in\Lambda}\mathscr C(X,X_\lambda)
\longrightarrow
\mathscr C\left(X,\coprod_{\lambda\in\Lambda}X_\lambda\right)
$$
is an isomorphism.

\item Suppose that $\mathscr C$ admits filtered colimits.  An object
$X\in\mathscr C$ is \emph{finitely presented} if, for every filtered
diagram $(X_i)_{i\in I}$, the canonical morphism
$$
\Psi_X\colon\varinjlim_{i\in I}\mathscr C(X,X_i)
\longrightarrow
\mathscr C\left(X,\varinjlim_{i\in I}X_i\right)
$$
is an isomorphism.

\end{enumerate}
 
\end{Defn}

\begin{Remark}
\begin{enumerate}[$(1)$]

\item An object $X\in\sC$ is compact if and only if every morphism
$X\to\coprod_{\lambda\in\Lambda}X_\lambda$ factors through a finite
subcoproduct.

\item Compact objects and finitely presented objects are closed under
finite coproducts and direct summands. Whenever the relevant
cokernels exist, the cokernel of a morphism between two compact
(respectively, finitely presented) objects is again compact
(respectively, finitely presented).

\end{enumerate}    

\end{Remark}

\medskip
The following result, quoted from
\cite[Proposition~3.2.9]{KMSP}, shows that every finitely presented
object in an additive category admitting filtered colimits is compact.

\begin{Lemma}\label{fc-cop}
Let $\sC$ be an additive category admitting filtered colimits. Then
$\sC$ admits arbitrary coproducts. Moreover, if $\sD$ is another
additive category admitting filtered colimits and
$
F\colon\sC\to\sD
$
preserves filtered colimits, then $F$ preserves arbitrary
coproducts.
\end{Lemma}

\subsection{Functor categories}

Fix an additive category $\sC$. We denote by
$
{\rm Mod}\,\sC
$ the category of additive functors $\sC^{\op}\to\Ab$, with
natural transformations as morphisms. In particular, ${\rm Mod}\,\sC$ is a locally small abelian category when $\sC$ is essentially small.

For each $X\in\sC$, the representable functor $\sC(-,X)$ is projective
in ${\rm Mod}\,\sC$, since the Yoneda lemma yields a natural isomorphism
$
\Hom(\sC(-,X),F)\cong F(X).
$
Following Auslander \cite{au-co}, a functor $F\in{\rm Mod}\,\sC$ is called
\emph{coherent} if it admits a projective presentation
$$
\sC(-,Y)\longrightarrow\sC(-,X)\longrightarrow F\longrightarrow0
$$
for some $X,Y\in\sC$. We write ${\rm mod}\,\sC$ for the full
subcategory of ${\rm Mod}\,\sC$ consisting of coherent functors. If $\sC$
admits weak kernels, then ${\rm mod}\,\sC$ is an abelian category. The Yoneda functor
$$
h\colon\sC\longrightarrow\rm mod\,\sC,
\qquad
X\longmapsto\sC(-,X),
$$
is fully faithful.

Let $\mathcal D$ be a set of objects of $\sC$, regarded as a full
subcategory. We denote by $\Mod\,\mathcal D$ the category of additive
functors from $\mathcal D^{\op}$ to $\Ab$. If
$j\colon\mathcal D^{\op}\hookrightarrow\sC^{\op}$ denotes the inclusion, then,
for each $F\in\Mod\,\sC$, we write
$
F|_{\mathcal D}=F\circ j
$
for the restriction of $F$ to $\mathcal D$.

\section{The Eilenberg--Watts theorem}

Throughout this section, $\cA$ is a cocomplete abelian category. We
denote by $\cP$ its full subcategory of projective objects. If $P$ is
a projective generator, then $\cP=\Add P$.

The following lemma provides an abelian analogue of the restricted
Yoneda construction; compare \cite[Lemma 3]{HKBC}. The projective generator $P$ ensures
that every object of $\cA$ admits a projective presentation. Thus, the restrictions of representable functors to $\cP$ are coherent.
The projectivity of the objects in $\mathcal P$ yields the exactness
of the restricted Yoneda functor, while the coherent functor
description shows that it preserves arbitrary coproducts. This
strengthens the coproduct statement in \cite[Lemma~3]{HKBC}, where
only countable coproducts are considered.

\begin{Lemma}\label{Re-Yo}
Let $\cA$ be a cocomplete abelian category with a projective
generator. Then the restricted Yoneda functor
$$
h\colon \cA\longrightarrow{\rm mod}{\mathcal P},
\qquad
X\longmapsto \cA(-,X)|_{\mathcal P},
$$
is exact and preserves coproducts.
\end{Lemma}

\begin{proof}
Let $P$ be a projective generator of $\cA$.
Since $\mathcal P=\Add P$ is closed under arbitrary coproducts,
\cite[Lemma~1]{HKBC} implies that ${\rm mod}\,\mathcal P$ admits
arbitrary coproducts and that the Yoneda functor
$$
\mathcal P\longrightarrow{\rm mod}\,\mathcal P,
\qquad
Q\longmapsto\mathcal P(-,Q),
$$
preserves them. Moreover, $\mathcal P$ has weak kernels, since
$\cA$ has enough projective objects. Hence ${\rm mod}\,\mathcal P$
is an abelian category.
Let $X\in\cA$. There exists an
exact sequence
$$
P_1\longrightarrow P_0\longrightarrow X\longrightarrow0
$$
with $P_0,P_1\in\mathcal P$. Hence restricting the corresponding representable
functors to $\mathcal P$ yields an exact sequence
$$
\mathcal P(-,P_1)\longrightarrow
\mathcal P(-,P_0)\longrightarrow
\cA(-,X)|_{\mathcal P}\longrightarrow0.
$$
Thus $h(X)$ is coherent. Let $(X_i)_{i\in I}$ be a family of objects of $\cA$. For each
$i\in I$, choose an exact sequence
$$
P_{i,1}\longrightarrow P_{i,0}\longrightarrow X_i\longrightarrow0
$$
with $P_{i,0},P_{i,1}\in\mathcal P$, we obtain an exact sequence
$$
\coprod_{i\in I}P_{i,1}\longrightarrow
\coprod_{i\in I}P_{i,0}\longrightarrow
\coprod_{i\in I}X_i\longrightarrow0.
$$
Using the fact that the Yoneda functor
$\mathcal P\to{\rm mod}\,\mathcal P$ preserves arbitrary coproducts,
we obtain an exact sequence
$$
\mathcal P\left(-,\coprod_{i\in I}P_{i,1}\right)
\longrightarrow
\mathcal P\left(-,\coprod_{i\in I}P_{i,0}\right)
\longrightarrow
\coprod_{i\in I}h(X_i)
\longrightarrow0.
$$
On the other hand, applying the functor $h$ to the preceding
sequence in $\cA$ gives
$$
\mathcal P\left(-,\coprod_{i\in I}P_{i,1}\right)
\longrightarrow
\mathcal P\left(-,\coprod_{i\in I}P_{i,0}\right)
\longrightarrow
h\left(\coprod_{i\in I}X_i\right)
\longrightarrow0.
$$
The first morphisms in these two sequences agree under the canonical
identifications. Hence comparison of their cokernels yields a natural
isomorphism
$$
\coprod_{i\in I}h(X_i)
\xrightarrow{\sim}
h\left(\coprod_{i\in I}X_i\right).
$$
Therefore, $h$ preserves arbitrary coproducts.
\end{proof}

\medskip

The following proposition establishes restricted Eilenberg--Watts representability: on the subcategory generated by a projective generator, sending coproducts to products suffices, without requiring exactness. The representing object arises from a projective presentation.

\begin{Prop}\label{Re-p}
Let $\cA$ be a cocomplete abelian category with a projective
generator, and let
$
F\colon\cA^{\op}\longrightarrow\Ab
$
be a functor sending coproducts to products.
Then there exists an object $X\in\cA$ such that 
$
F|_{\mathcal P}\cong\cA(-,X)|_{\mathcal P}$. Moreover, there is an exact sequence
$$
\xymatrixcolsep{18pt}
\xymatrix{
0\ar[r]&
\cA\left(-,\coprod_{i\geq0}X_i\right)|_{\mathcal P}
\ar[rr]^-{\cA(-,1-a)|_{\mathcal P}}
&&
\cA\left(-,\coprod_{i\geq0}X_i\right)|_{\mathcal P}
\ar[r]
&
F|_{\mathcal P}
\ar[r]
&
0,
}
$$
where $X_i=X$ and $a=(a_i)_{i\ge 0}\colon\coprod_{i\geq0}X_i\to
\coprod_{i\geq0}X_i$ with
$a_i=1_X\colon X_i\to X_{i+1}$. In particular,
$
F|_{\mathcal P}
\cong
\varinjlim_{i\geq0}\cA(-,X_i)|_{\mathcal P}.
$
\end{Prop}

\begin{proof}
We first construct an epimorphism from a restricted representable
functor onto $F|_{\mathcal P}$. Let $P$ be a projective generator of $\cA$. Denote  $\Lambda$ the abelian group $F(P)$, and put
$
Y=\coprod_{\lambda\in\Lambda}P_\lambda,$ with $ P_\lambda=P.$ Since $F$ sends coproducts to products, there is a natural
isomorphism
$
F(Y)
\cong
\prod_{\lambda\in\Lambda}F(P_\lambda)
=
\prod_{\lambda\in\Lambda}F(P).
$
Let
$\xi=(\lambda)_{\lambda\in\Lambda}\in F(Y)$
be the element whose $\lambda$-component is $\lambda\in F(P)$.
By the Yoneda lemma, $\xi$ determines a natural transformation
$
\phi\colon\cA(-,Y)\longrightarrow F.
$
More explicitly, for every $M\in\cA$ and every
$m\in\cA(M,Y)$, one has
$
\phi_M(m)=F(m)(\xi).
$
Let
$
q_\lambda\colon P_\lambda\longrightarrow Y
$
be the canonical morphism. By the choice of $\xi$, we have
$
\phi_P(q_\lambda)
=
F(q_\lambda)(\xi)
=
\lambda.
$
Thus
$
\phi_P\colon\cA(P,Y)\longrightarrow F(P)
$
is an epimorphism. We claim that $\phi_U$ is an epimorphism for every
$U\in\mathcal P$. First, let $Q$ be a coproduct of copies of
$P$. Since both $\cA(-,Y)$ and $F$ send coproducts to products, the
map
$
\phi_{Q}\colon
\cA(Q,Y)\longrightarrow F(Q)
$
identifies with the product of copies of $\phi_P$ and is therefore
an epimorphism. Every object of $\mathcal P$ is a direct
summand of some $Q$. By naturality, $\phi_U$ is then a
retract of $\phi_{Q}$, and hence it is also an epimorphism.
Thus,
$
\phi|_{\mathcal P}\colon
\cA(-,Y)|_{\mathcal P}\longrightarrow F|_{\mathcal P}
$
is an epimorphism.

Let
$
0\longrightarrow K
\xrightarrow{\alpha}
\cA(-,Y)
\xrightarrow{\phi}
F
$
be the kernel sequence in ${\rm Mod}\cA$. Since kernels commute
with products in $\Ab$, the functor $K$ also sends coproducts to
products. Applying the preceding construction to $K$, we obtain an
object $Z\in\cA$ and a natural transformation
$
\beta\colon\cA(-,Z)\longrightarrow K
$
such that
$
\beta|_{\mathcal P}\colon
\cA(-,Z)|_{\mathcal P}\longrightarrow K|_{\mathcal P}
$
is an epimorphism.
By the Yoneda lemma, the composite
$$
\alpha\circ\beta\colon
\cA(-,Z)\longrightarrow\cA(-,Y)
$$
is of the form $\cA(-,g)$ for a unique morphism
$
g\colon Z\longrightarrow Y.
$
It follows that
$$
\cA(-,Z)|_{\mathcal P}
\xrightarrow{\cA(-,g)|_{\mathcal P}}
\cA(-,Y)|_{\mathcal P}
\xrightarrow{\phi|_{\mathcal P}}
F|_{\mathcal P}
\longrightarrow0
$$
is exact. Consider an exact sequence
$
Z\xrightarrow{g}Y\xrightarrow{f}X\longrightarrow0
$ in $\cA$. Applying $\cA(Q,-)$ to
the above exact sequence
gives an exact sequence
$$
\cA(Q,Z)
\xrightarrow{\cA(Q,g)}
\cA(Q,Y)
\xrightarrow{\cA(Q,f)}
\cA(Q,X)
\longrightarrow0.
$$ So, we obtain the induced isomorphism
$
\cA(-,X)|_{\mathcal P}
\xrightarrow{\sim}
F|_{\mathcal P}.
$

For all $i\geq0$, put
$
X_i=X
$ and
$
a_i=1_{X}\colon X_{i}\longrightarrow X_{i+1}
$, and let
$
q_i\colon X_i\longrightarrow \coprod_{i\geq0}X_i
$
be the canonical morphisms. Define the shift map
$
a\colon \coprod_{i\geq0}X_i\longrightarrow \coprod_{i\geq0}X_i
$
by
$
a\circ q_i=q_{i+1}\circ a_i.
$
Also, let
$
\varepsilon\colon \coprod_{i\geq0}X_i\longrightarrow X
$
be the morphism determined by
$
\varepsilon \circ q_i=1_{X}
$
for every $i\geq0$. There is a split exact sequence
$$
0\longrightarrow \coprod_{i\geq0}X_i
\xrightarrow{1-a}
\coprod_{i\geq0}X_i
\xrightarrow{\varepsilon}
X
\longrightarrow0.
$$
Indeed, define $\ell\colon \coprod_{i\geq0}X_i\to \coprod_{i\geq0}X_i$ by
$
\ell\circ q_0=0
$
and
$
\ell\circ q_n=-\sum_{k=0}^{n-1}q_k$ for $n\geq1.
$
A direct computation gives
$
\ell\circ(1-a)=1_{\coprod_{i\geq0}X_i},
$ $
\varepsilon\circ q_0=1_{X},
$
and
$
(1-a)\circ\ell+q_0\circ\varepsilon=1_{\coprod_{i\geq0}X_i}.
$
Thus the preceding sequence is split exact. Applying the exact restricted Yoneda functor
$
h=\cA(-,-)|_{\mathcal P}
$
and using
$
\cA(-,X)|_{\mathcal P}
\cong
F|_{\mathcal P},
$
we obtain the required exact sequence
$$
\xymatrixcolsep{18pt}
\xymatrix{
0\ar[r]&
\cA(-,\coprod_{i\geq0}X_i)|_{\mathcal P}
\ar[rr]^-{\cA(-,1-a)|_{\mathcal P}}
&&
\cA(-,\coprod_{i\geq0}X_i)|_{\mathcal P}
\ar[r]
&
F|_{\mathcal P}
\ar[r]
&
0.
}
$$ Finally, the direct system below is constant with identity
transition maps, and hence
$
\varinjlim_{i\geq0}\cA(-,X_i)|_{\mathcal P}
\cong
\cA(-,X)|_{\mathcal P}
\cong
F|_{\mathcal P}.
$
\end{proof}

The following theorem
may be viewed as an extension of the contravariant Hom-form of the
Eilenberg--Watts theorem \cite[Theorem~3.36]{RJ-ho} from module
categories to cocomplete abelian categories with a projective
generator.

\begin{Theo}\label{p-Hom}

Let $\cA$ be a cocomplete abelian category with a projective
generator. Then a functor $F\colon\cA^{\op}\to\Ab$ is representable
if and only if it is left exact and sends coproducts to products.
            
\end{Theo}

\begin{proof} We only need to prove the sufficiency. Let $P$ be a projective
generator of $\cA$. Suppose that $F:\cA^{\rm op}\to \Ab$ is left exact and sends coproducts to products. By Proposition \ref{Re-p}, there exists a natural isomorphism $F\vert_{\mathcal{P}}\cong \cA(-,X)\vert_{\mathcal{P}}$ for some $X\in \cA.$ Given an object $Y\in \cA$, there exists a projective presentation $\xymatrix{P_1 \ar[r]^-{} &P_0\ar[r]^-{} &Y\ar[r]^-{}&0}$ with $P_0, P_1\in \mathcal{P}$. Thus, we obtain a commutative diagram with exact rows $$\xymatrix{0\ar[r] &F(Y)\ar[r]^-{}&F(P_0)  \ar[r]^-{}\ar[d]^{\cong} & F(P_1)\ar[d]^{\cong}\\ 0 \ar[r]^-{} &\cA(Y,X)\ar[r]^-{}&\cA(P_0,X)  \ar[r]^-{} & \cA(P_1,X).
}$$
This induces an isomorphism $F(Y)\cong\cA(Y,X)$. These isomorphisms
are natural in $Y$, and therefore $F$ is representable.
\end{proof}

\begin{Exam}
A cocomplete abelian category with a projective generator need not be
equivalent to a module category over a unital ring. Recall that such
an equivalence exists precisely when the category admits a compact
projective generator. We give several examples.

\begin{enumerate}[$(1)$]

\item The category $\Ab^{\op}$ is cocomplete and
$\mathbb Q/\mathbb Z$ is a projective generator, since
$\mathbb Q/\mathbb Z$ is an injective cogenerator of $\Ab$. However,
$\Ab^{\op}$ is not Grothendieck: filtered colimits in $\Ab^{\op}$
correspond to inverse limits in $\Ab$, which are not exact. Hence
$\Ab^{\op}$ cannot be equivalent to a module category.

\item Let $k$ be a field and let $\Lambda$ be an infinite set. The product
category
$
\cA=\prod_{\lambda\in \Lambda}\Mod k
$
is a cocomplete Grothendieck abelian category. For each $\lambda\in \Lambda$, let
$P_\lambda$ be the object whose $i$-th component is $k$ and whose other
components are zero. Then
$
P=\coprod_{\lambda\in \Lambda}P_\lambda=(k)_{\lambda\in \Lambda}
$
is a projective generator of $\cA$. Nevertheless, every compact
object of $\cA$ has only finitely many nonzero components, each of
which is finite-dimensional. Consequently, $\cA$ has no compact
generator and hence is not equivalent to $\Mod R$ for any
unital ring $R$.

\item Let $R$ be a unital ring. The category
${\rm C}(\Mod R)$ of unbounded chain complexes of right $R$-modules is a
cocomplete abelian category. For each $n\in\mathbb Z$, let $\mathbb D^n(R)$
denote the disk complex concentrated in degrees $n$ and $n-1$, with
identity differential. Since
$
\Hom_{{\rm C}(R)}(\mathbb D^n(R),X)\cong X_n,
$
the objects $\mathbb D^n(R)$ are compact projective, and
$
P=\coprod_{n\in\mathbb Z}\mathbb D^n(R)
$
is a projective generator. On the other hand, every compact
projective object is a direct summand of a finite coproduct of the
$\mathbb D^n(R)$ and therefore cannot generate complexes concentrated in
arbitrarily distant degrees. Thus ${\rm C}(\Mod R)$ has no compact
projective generator and is not equivalent to a module category over
a unital ring.

\item More generally, let $\sC$ be a small preadditive category
with infinitely many objects. Then
$
\Mod\mathcal\, \sC
$
is a cocomplete Grothendieck abelian category, and
$
\coprod_{C\in\sC}\mathcal \sC(-,C)
$
is a projective generator. If no finite family of objects generates
$\sC$, then $\Mod\,\sC$ has no compact projective
generator and hence is not equivalent to $\Mod R$ for any
unital ring $R$.

\end{enumerate}
    
\end{Exam}

\medskip
The preceding result is closely related to Freyd's Special Adjoint
Functor Theorem. Indeed, a cocomplete abelian category with a
generator is co-well-powered, and an additive right exact functor
preserving coproducts preserves all small colimits. Thus the existence
of a right adjoint also follows from the dual Special Adjoint Functor
Theorem. Our proof, however, derives the result directly from the
Hom-type Eilenberg--Watts representability theorem. In this sense, it
extends the familiar adjoint-functor criterion for module categories
to cocomplete abelian categories with a projective generator.

\begin{Prop}
\label{ad-f}
Let $\cA$ be cocomplete abelian category with a projective generator. Then $\cA$ is complete.
Moreover, for any abelian
category $\cB$ and any covariant functor
$
F\colon\cA\to\cB,
$
the following statements are equivalent:

\begin{enumerate}[$(1)$]

\item The functor $F$ admits a right adjoint.

\item The functor $F$ is right exact and preserves coproducts.

\end{enumerate}

In this case, every right adjoint of $F$ is left exact.
\end{Prop}

\begin{proof}
For a family $(X_i)_{i\in I}$ of objects of $\cA$, the functor
$$
\prod_{i\in I}\cA(-,X_i)\colon\cA^{\op}\longrightarrow\Ab
$$
is left exact and sends coproducts to products. By
Theorem~\ref{p-Hom}, it is representable. Its representing object is
the product $\prod_{i\in I}X_i$, and hence $\cA$ is complete.

Suppose that $F$ admits a right adjoint. Then $F$ is a left adjoint
and therefore preserves all colimits. In particular, it preserves
coproducts and cokernels, so it is right exact.
Conversely, suppose that $F$ is right exact and preserves
coproducts. For each $Y\in\cB$, the functor
$\cB(F(-),Y)\colon\cA^{\op}\longrightarrow\Ab
$
is left exact and sends coproducts to products. By
Theorem~\ref{p-Hom}, there exists an object $G(Y)\in\cA$ and a
natural isomorphism
$$
\cB(F(-),Y)\cong\cA(-,G(Y)).
$$
The Yoneda lemma makes the assignment $Y\mapsto G(Y)$ functorial and
yields an adjunction $F\dashv G$. Finally, since $G$ is a right
adjoint, it preserves limits and is therefore left exact.
\end{proof}

\section{The dual Eilenberg--Watts theorem} 

Let $\cA$ be a complete abelian category. Given an object $X\in \cA$, we shall denote by ${\rm Prod} X$ the full subcategory of $\cA$ consisting of
all direct summands of arbitrary products of copies of $X$.

\begin{Lemma}\label{Re-coY}
Let $\cA$ be a complete abelian category with an injective
cogenerator $E$, and put $\mathcal E={\rm Prod} E$. Then the dual restricted Yoneda functor
$$
h^\vee\colon
\cA\longrightarrow
\bigl({\rm mod}(\mathcal E^{\op})\bigr)^{\op},
\qquad
X\longmapsto\cA(X,-)|_{\mathcal E},
$$
is exact and preserves products.
\end{Lemma}

\begin{proof}
The opposite category $\cA^{\op}$ is a cocomplete abelian category,
and $E$ is a projective generator of $\cA^{\op}$. Moreover,
$
\Add_{\cA^{\op}}E
=
\mathcal E^{\op}.
$
By Lemma~\ref{Re-Yo}, the functor
$$
\cA^{\op}\longrightarrow {\rm mod}(\mathcal E^{\op}),
\qquad
X\longmapsto
\cA^{\op}(-,X)|_{\mathcal E^{\op}}
$$
is exact and preserves coproducts. Equivalently, $h^\vee$
is exact and preserves products.
\end{proof}

\begin{Prop}\label{Re-cp}
Let $\cA$ be a complete abelian category with an injective
cogenerator $E$, and put $\mathcal E={\rm Prod}E$. Let
$
G\colon\cA\to\Ab
$
be a functor preserving products. Then there exists
$X\in\cA$ such that
$
G|_{\mathcal E}\cong\cA(X,-)|_{\mathcal E}.
$
Moreover, there is an exact
sequence
$$
\xymatrixcolsep{18pt}
\xymatrix{
0\ar[r]&
\cA\left(\prod_{i\geq0}X_i,-\right)|_{\mathcal E}
\ar[rr]^-{\cA(1-a,-)|_{\mathcal E}}
&&
\cA\left(\prod_{i\geq0}X_i,-\right)|_{\mathcal E}
\ar[r]&
G|_{\mathcal E}
\ar[r]&0,
}
$$
where $X_i=X$ and $a=(a_i)_{i\ge 0}\colon\prod_{i\geq0}X_i\to
\prod_{i\geq0}X_i$ with
$a_i=1_X\colon X_{i+1}\to X_i$. In
particular,
$
G|_{\mathcal E}
\cong
\varinjlim_{i\geq0}\cA(X_i,-)|_{\mathcal E}
$.
\end{Prop}

\begin{proof}
Apply Proposition~\ref{Re-p} to
$\cA^{\op}$. The object $E$ is a projective generator of
$\cA^{\op}$, and
$
{\rm Add}_{\cA^{\op}}E
=
({\rm Prod}_{\cA}E)^{\op}
=
\mathcal E^{\op}.
$
Moreover, the functor
$
G\colon(\cA^{\op})^{\op}=\cA\to\Ab
$
sends coproducts in $\cA^{\op}$, namely products
in $\cA$, to products in $\Ab$. Proposition~\ref{Re-p} therefore
gives an object $X\in\cA$ such that
$
G|_{\mathcal E}
\cong
\cA^{\op}(-,X)|_{\mathcal E^{\op}}
=
\cA(X,-)|_{\mathcal E}.
$ Since 
$
\coprod_{\cA^{\op},\,i\geq0}X_i
=
\prod_{\cA,\,i\geq0}X_i,
$
the shift map in $\cA^{\op}$ corresponds to the morphism
$a\colon\prod_{i\geq0}X_i\to\prod_{i\geq0}X_i$ determined by
$p_i\circ a=p_{i+1}$.
Thus the exact sequence in Proposition~\ref{Re-p} becomes
$$
\xymatrixcolsep{18pt}
\xymatrix{
0\ar[r]&
\cA\left(\prod_{i\geq0}X_i,-\right)|_{\mathcal E}
\ar[rr]^-{\cA(1-a,-)|_{\mathcal E}}
&&
\cA\left(\prod_{i\geq0}X_i,-\right)|_{\mathcal E}
\ar[r]&
G|_{\mathcal E}
\ar[r]&0.
}
$$
Finally, Proposition~\ref{Re-p} also yields
$
G|_{\mathcal E}
\cong
\varinjlim_{i\geq0}\cA(X_i,-)|_{\mathcal E}.
$
\end{proof}

The following theorem is the categorical dual of
Theorem~\ref{p-Hom}, rather than the dual Eilenberg--Watts theorem
in its classical formulation.

\begin{Theo}\label{i-Hom}
Let $\cA$ be a complete abelian category with an injective
cogenerator. Then a functor
$
G\colon\cA\to\Ab
$
is left exact and preserves products if and only if it is
representable.
\end{Theo}

\begin{proof}
Apply Theorem~\ref{p-Hom} to $\cA^{\op}$. Indeed, $\cA^{\op}$ is a
cocomplete abelian category with a projective generator, and products
in $\cA$ are coproducts in $\cA^{\op}$. Hence there exists
$X\in\cA$ such that
$
G\cong\cA^{\op}(-,X)=\cA(X,-).
$
The converse is immediate.
\end{proof}

Following \cite[pp.~50--51]{RJ-ho}, an inverse system in a category
$\cC$ is a contravariant functor from a quasi-ordered set $\Lambda$ to
$\cC$; the index set $\Lambda$ is not assumed to be directed. Its inverse
limit is denoted by
$
\varprojlim_{\lambda\in \Lambda}X_\lambda.
$

The following corollary extends the dual
Eilenberg--Watts theorem \cite[Theorem~3.38]{RJ-ho} from module
categories to complete abelian categories with an injective
cogenerator.

\begin{Cor}\label{li-Hom}
Let $\cA$ be a complete abelian category with an injective
cogenerator. Then a functor
$
G\colon\cA\to\Ab
$ is representable if and only if it is left exact and preserves all inverse limits.
\end{Cor}

\begin{proof}
Every representable functor is left exact and preserves limits. Conversely, suppose
that $G$ is left exact and preserves inverse limits. For any family
$(X_\lambda)_{\lambda\in \Lambda}$, let $\mathcal S(\Lambda)$ denote the directed set of
finite subsets of $\Lambda$. Then
$
\prod_{\lambda\in \Lambda}X_\lambda
\cong
\varprojlim_{J\in\mathcal S(\Lambda)}
\prod_{j\in J}X_j.
$
Since $G$ preserves inverse limits and finite products, it follows
that
$
G\left(\prod_{\lambda\in \Lambda}X_\lambda\right)
\cong
\prod_{\lambda\in \Lambda}G(X_\lambda).
$
Thus $G$ preserves products, and the assertion follows from Theorem \ref{i-Hom}.
\end{proof}

\begin{Exam}
Let $k$ be a field and let $\Lambda$ be an infinite set. The category
$
\cA=\prod_{\lambda\in \Lambda}\Mod k
$
is a complete abelian category with injective cogenerator
$
E=(k)_{\lambda\in \Lambda}.
$
However, every compact object of $\cA$ has only finitely many
nonzero components, so $\cA$ has no compact generator. Since
$\Mod R$ has the compact projective generator $R$
for every unital ring $R$, the category $\cA$ is not
equivalent to $\Mod R$.
\end{Exam}

\begin{Prop}\label{dual-ad-f}
Let $\cA$ be a complete abelian category with an injective
cogenerator. Then, $\cA$ is cocomplete. Moreover, for any abelian
category $\cB$ and any covariant functor
$
F\colon\cA\to\cB,
$
the following statements are equivalent:

\begin{enumerate}[$(1)$]

\item $F$ admits a left adjoint.

\item $F$ is left exact and preserves products.

\end{enumerate}

In this case, every left adjoint of $F$ is right exact.
\end{Prop}

\begin{proof}
For any family $(X_i)_{i\in I}$ of objects of $\cA$, the functor
$
\prod_{i\in I}\cA(X_i,-)\colon\cA\to\Ab
$
is left exact and preserves products. By Theorem~\ref{i-Hom},
it is representable. Its representing object is the coproduct
$\coprod_{i\in I}X_i$. Thus $\cA$ has arbitrary coproducts and,
since it is abelian, is cocomplete. If $F$ admits a left adjoint, then $F$ preserves limits. In particular, it is left exact and
preserves products. Conversely, suppose that $F$ is left exact and preserves products.
Given $Y\in\cB$, the functor
$
\cB(Y,F(-))\colon\cA\to\Ab
$
is left exact and preserves products. By Theorem~\ref{i-Hom},
there exist an object $G(Y)\in\cA$ and a natural isomorphism
$
\cB(Y,F(-))\cong\cA(G(Y),-).
$
The Yoneda lemma makes the assignment $Y\mapsto G(Y)$ functorial
and yields an adjunction $G\dashv F$. Finally, every left adjoint
preserves cokernels and is therefore right exact.
\end{proof}

\section{Locally finitely presented Grothendieck categories}

Recall that an abelian category $\cA$ is called \emph{Grothendieck}
if it is cocomplete, filtered colimits in $\cA$ are exact, and $\cA$
admits a generator. A Grothendieck abelian category $\cA$ is called \emph{locally
finitely presented} if it admits a set of finitely presented
generators. In this case, every object of $\cA$ is a filtered colimit
of finitely presented objects; see \cite{LoAc}.

In this section, we prove the following representability results for
a locally finitely presented Grothendieck abelian category $\cA$:
\begin{enumerate}[$(1)$]

\item A functor
$
F\colon\cA^{\op}\to\Ab
$
is left exact and sends coproducts to products if and only if it is
representable.

\item A functor
$
G\colon\cA\to\Ab
$
is left exact and preserves products if and only if it is
representable.

\end{enumerate}

Every Grothendieck abelian category is complete and admits an
injective cogenerator. Hence Statement~$(2)$ follows immediately
from Theorem~\ref{i-Hom}. On the other hand, a locally finitely
presented Grothendieck category is only required to admit a set of
finitely presented generators, which need not be projective.
Therefore, Theorem~\ref{p-Hom} cannot be applied directly to prove
Statement~$(1)$, and a separate argument is required.

\medskip
\begin{Exam}
    
\begin{enumerate}[$(1)$]

\item Let
$
\mathbb P_k^1=\operatorname{Proj}k[x_0,x_1]
$
be the projective line over a field $k$, and let
$
\cA=\operatorname{Qcoh}(\mathbb P_k^1)
$
be the category of quasi-coherent
$\mathcal O_{\mathbb P_k^1}$-modules; see \cite[Chapter~II,
Section~5]{RH-A}. The category $\cA$ is a locally finitely
presented Grothendieck category, and
$
\{\mathcal O_{\mathbb P^1}(n)\mid n\in\mathbb Z\}
$
is a set of finitely presented generators. However, these objects
are not projective. Indeed,
$$
\Ext_{\cA}^1\bigl(\mathcal O(n),\mathcal O(n-2)\bigr)
\cong
H^1\bigl(\mathbb P_k^1,\mathcal O(-2)\bigr)
\cong k.
$$
Thus finitely presented generators need not be projective; see also
\cite{ES-Q}.

\item The category $\Ab^{\op}$ is cocomplete and has the projective
generator $\mathbb Q/\mathbb Z$. However, it is not Grothendieck.
Indeed, filtered colimits in $\Ab^{\op}$ correspond to cofiltered
inverse limits in $\Ab$, which are not exact. For example, for a
prime $p$, consider
the inverse system
$
0\longrightarrow p^n\mathbb Z\longrightarrow\mathbb Z
\longrightarrow\mathbb Z/p^n\mathbb Z\longrightarrow0.
$
Taking inverse limits yields
$
0\longrightarrow0\longrightarrow\mathbb Z
\longrightarrow\mathbb Z_p,
$
and the canonical map $\mathbb Z\to\mathbb Z_p$ is not surjective.
Thus filtered colimits in $\Ab^{\op}$ are not exact.

\end{enumerate}

\end{Exam}
\medskip

The following statement shows that the standard telescope presentation
of a sequential colimit remains exact after applying
$\cA(M,-)$ for a finitely presented object $M$. Although $M$
need not be projective, finite presentability allows us to identify
the resulting sequence with the corresponding telescope sequence
in $\Ab$.

\begin{Lemma}\label{1-sh}
Let $\cA$ be a cocomplete abelian category, and let
$$
X_0\xrightarrow{f_0}X_1\xrightarrow{f_1}X_2\longrightarrow\cdots
$$
be a direct system. Then, for every finitely presented object
$M\in\cA$, there is a short exact sequence
$$
\xymatrix{
0\ar[r]&
\cA\left(M,\coprod_{i\geq0}X_i\right)
\ar[r]^-{\cA(M,1-f)}&
\cA\left(M,\coprod_{i\geq0}X_i\right)
\ar[r]^-{\cA(M,g)}&
\cA\left(M,\varinjlim_{i\geq0}X_i\right)
\ar[r]&0,
}
$$ where
$
f=(f_i)_{i\ge 0}\colon\coprod_{i\geq0}X_i\longrightarrow\coprod_{i\geq0}X_i
$ and
$
g\colon\coprod_{i\geq0}X_i\longrightarrow
\varinjlim_{i\geq0}X_i
$
is the canonical morphism.
\end{Lemma}

\begin{proof}
Let $\alpha=(\alpha_i)_{i\ge 0}:\coprod_{i\geq0}\cA(M,X_i)\to \coprod_{i\geq0}\cA(M,X_i)$ with $\alpha_i=\cA(M,f_i)$. We have a short exact sequence in $\Ab$ 
$$
0\longrightarrow\coprod_{i\geq0}\cA(M,X_i)
\xrightarrow{1-\alpha}
\coprod_{i\geq0}\cA(M,X_i)
\longrightarrow
\varinjlim_{i\geq0}\cA(M,X_i)
\longrightarrow0.
$$
In view of \cite[Proposition 2.2.9]{KMSP} and \cite[page 343]{HKHK}, since $M$ is finitely presented, we obtain a commutative diagram
$$
\xymatrixcolsep{22pt}
\xymatrix{
0\ar[r]&
\coprod_{i\geq0}\cA(M,X_i)
\ar[r]^-{1-\alpha}\ar[d]^-{\Phi_M}_{\cong}&
\coprod_{i\geq0}\cA(M,X_i)
\ar[r]^-\beta\ar[d]^-{\Phi_M}_{\cong}&
\varinjlim_{i\geq0}\cA(M,X_i)
\ar[r]\ar[d]^-{\Psi_M}_{\cong}&0\\
0\ar[r]&
\cA\left(M,\coprod_{i\geq0}X_i\right)
\ar[r]^-{\cA(M,1-f)}&
\cA\left(M,\coprod_{i\geq0}X_i\right)
\ar[r]^-{\cA(M,g)}&
\cA\left(M,\varinjlim_{i\geq0}X_i\right)
\ar[r]&0
}
$$ where $\beta=(\Psi_M^{-1}\circ\cA(M,s_i))_{i\ge 0}$ with $s_j:X_j\to \varinjlim_{i\ge0}X_i$ the canonical morphisms.
Hence the lower row is exact.
\end{proof}

Inspired by the telescope construction in Brown representability \cite{NA-GB},
we establish restricted representability on $\Add\mathfrak S$
using finite presentability, without requiring the generators
to be projective.

\begin{Prop}\label{fp-F}

Let $\cA$ be a locally finitely presented Grothendieck abelian
category, let $\mathfrak S$ be a set of finitely presented
generators, and put $\mathcal S=\Add\mathfrak S$. If
$F\colon\cA^{\op}\to\Ab$ is left exact and sends coproducts to
products, then there is an exact sequence
$$
\xymatrixcolsep{18pt}
\xymatrix{
0\ar[r]&
\cA\left(-,\coprod_{i\geq0}X_i\right)|_{\mathcal S}
\ar[rr]^-{\cA(-,1-f)|_{\mathcal S}}
&&
\cA\left(-,\coprod_{i\geq0}X_i\right)|_{\mathcal S}
\ar[r]
&
F|_{\mathcal S}
\ar[r]
&
0,
}
$$
where $
f=(f_i)_{i\ge 0}\colon\coprod_{i\geq0}X_i\longrightarrow\coprod_{i\geq0}X_i
$ for some morphisms
$f_i\colon X_i\to X_{i+1}$. In particular,
$
F|_{\mathcal S}
\cong
\cA(-,\varinjlim_{i\geq0}X_i)|_{\mathcal S}.
$

\end{Prop}

\begin{proof}
Put
$
\Lambda_0=\{(S,\lambda)\mid S\in\mathfrak S,\ 
\lambda\in F(S)\}
$
and
$
X_0=\coprod_{(S,\lambda)\in\Lambda_0}S_{(S,\lambda)},$ with $ S_{(S,\lambda)}=S.
$
Since $F$ sends coproducts to products, there is an element
$
\xi_0\in F(X_0)
$
whose $(S,\lambda)$-component is $\lambda$. By the Yoneda lemma,
$\xi_0$ induces a natural transformation
$$
\phi_0\colon\cA(-,X_0)\longrightarrow F,
\qquad
(\phi_0)_M(m)=F(m)(\xi_0).
$$
If
$
q_{(S,\lambda)}\colon S\to X_0
$
is the canonical morphism, then
$
(\phi_0)_S(q_{(S,\lambda)})=\lambda.
$
Thus $(\phi_0)_S$ is surjective for every $S\in\mathfrak S$.

Suppose inductively that
$
\phi_n\colon\cA(-,X_n)\to F
$
has been constructed and that $(\phi_n)_S$ is surjective for every
$S\in\mathfrak S$. Put
$
K_n=\Ker\phi_n.
$
Since kernels commute with products in $\Ab$, the functor $K_n$ also
sends coproducts to products. Repeating the preceding construction,
we obtain an object $Y_n\in\cA$ and a natural transformation
$
\beta_n\colon\cA(-,Y_n)\longrightarrow K_n
$
such that $(\beta_n)_S$ is surjective for every $S\in\mathfrak S$.
Let $\kappa_n\colon K_n\to\cA(-,X_n)$ be the kernel inclusion. The composite
$$
\cA(-,Y_n)\xrightarrow{\beta_n}K_n
\xrightarrow{\kappa_n}\cA(-,X_n)
$$
is induced by a morphism
$
g_n\colon Y_n\to X_n.
$
Complete it to an exact sequence
$$
Y_n\xrightarrow{g_n}X_n\xrightarrow{f_n}X_{n+1}\longrightarrow0.
$$
Applying $F$ to the above exact sequence and using the Yoneda lemma,
we obtain a commutative diagram with exact rows
$$
\xymatrixcolsep{12pt}
\xymatrix{
F(X_{n+1})\ar[d]^{\cong}\ar[rr]^-{F(f_n)}
&&F(X_n)\ar[d]^{\cong}\ar[rr]^-{F(g_n)}
&&F(Y_n)\ar[d]^{\cong}\\
\Hom_{}\bigl(\cA(-,X_{n+1}),F\bigr)
\ar[rr]^-{\cA(-,f_n)^*}
&&
\Hom_{}\bigl(\cA(-,X_n),F\bigr)
\ar[rr]^-{\cA(-,g_n)^*}
&&
\Hom_{}\bigl(\cA(-,Y_n),F\bigr),
}
$$
where
$
(-)^*=\Hom_{}(-,F).
$
By construction,
$$
\cA(-,g_n)^*(\phi_n)
=
\phi_n\circ\cA(-,g_n)
=
\phi_n\circ\kappa_n\circ\beta_n
=
0.
$$
Hence there exists
$
\phi_{n+1}\in
\Hom_{\Mod\cA}\bigl(\cA(-,X_{n+1}),F\bigr)
$
such that
$$
\phi_n
=
\cA(-,f_n)^*(\phi_{n+1})
=
\phi_{n+1}\circ\cA(-,f_n).
$$
Since $(\phi_n)_S$ is an epimorphism, so is
$(\phi_{n+1})_S$ for every $S\in\mathfrak S$. Fix $S\in\mathfrak S$ and write
$
\psi_n=\cA(S,f_n).
$
Then
$
\psi_n\bigl(\Ker(\phi_n)_S\bigr)=0,
$
because
$
\Ker(\phi_n)_S
=
\operatorname{Im}\cA(S,g_n)
$
and $f_n\circ g_n=0$. Define
$$
\phi_S\colon
\coprod_{i\geq0}\cA(S,X_i)\longrightarrow F(S); (x_i)_{i\geq0}\mapsto \sum_{i\geq0}(\phi_i)_S(x_i).
$$
Then
$$
\xymatrixcolsep{14pt}
\xymatrix{0\ar[r]&
\coprod_{i\geq0}\cA(S,X_i)\ar[r]^-{1-\psi}&
\coprod_{i\geq0}\cA(S,X_i)\ar[r]^-{\phi_S}&
F(S)\ar[r]&0}
$$
is exact. Indeed, \(1-\psi\) is injective by comparing components.
Let $x\in\Ker\phi_S$ have support in $\{0,\ldots,m\}$, say
$x=(x_0,\ldots,x_m,0,\ldots)$. Set
$y_0=x_0$ and
$y_n=x_n+\psi_{n-1}(y_{n-1})$ for $1\leq n\leq m$.
Then
$
(\phi_m)_S(y_m)
=
\sum_{n=0}^m(\phi_n)_S(x_n)=0,
$
and hence $\psi_m(y_m)=0$. Therefore,
$
x=(1-\psi)(y_0,\ldots,y_m,0,\ldots),
$
which proves exactness. Let
$
f\colon\coprod_{i\geq0}X_i\to\coprod_{i\geq0}X_i
$
be the shift morphism induced by the morphisms
$f_i\colon X_i\to X_{i+1}$. Since every
$S\in\mathfrak S$ is finitely presented, the canonical isomorphism
$
\coprod_{i\geq0}\cA(S,X_i)
\cong
\cA\left(S,\coprod_{i\geq0}X_i\right)
$
identifies $1-\psi$ with $\cA(S,1-f)$. Thus
$$
0\longrightarrow
\cA\left(S,\coprod_{i\geq0}X_i\right)
\xrightarrow{\cA(S,1-f)}
\cA\left(S,\coprod_{i\geq0}X_i\right)
\longrightarrow F(S)\longrightarrow0
$$
is exact for every $S\in\mathfrak S$. All three functors in this sequence send coproducts to products.
Since products are exact in $\Ab$, the sequence remains exact on
arbitrary coproducts of objects of $\mathfrak S$, and hence on their
direct summands. Therefore,
$$
0\longrightarrow
\cA\left(-,\coprod_{i\geq0}X_i\right)|_{\mathcal S}
\xrightarrow{\cA(-,1-f)|_{\mathcal S}}
\cA\left(-,\coprod_{i\geq0}X_i\right)|_{\mathcal S}
\longrightarrow
F|_{\mathcal S}\longrightarrow0
$$
is exact. For every $S\in\mathfrak S$, Lemma~\ref{1-sh} identifies
the cokernel with $\cA(S,\varinjlim_iX_i)$. Both $F$ and
$\cA(-,\varinjlim_iX_i)$ send coproducts to products. The
identification therefore extends to coproducts of objects of
$\mathfrak S$ and to their direct summands. Thus
$
F|_{\mathcal S}
\cong
\cA\left(-,\varinjlim_{i\geq0}X_i\right)|_{\mathcal S}.
$
\end{proof}

\begin{Remark}\label{i-cog}
In the proof of Proposition~\ref{fp-F}, since
$
F|_{\mathcal S}\cong\cA(-,\varinjlim_{i\geq0}X_i)|_{\mathcal S}
$
and $X_0,Y_0\in\mathcal S$, the left exactness of $F$ and
$\cA(-,\varinjlim_{i\geq0}X_i)$, applied to
$$
Y_0\longrightarrow X_0\longrightarrow X_1\longrightarrow0,
$$
yields an isomorphism
$
F(X_1)\cong\cA(X_1,\varinjlim_{i\geq0}X_i).
$
Since $Y_i\in\mathcal S$ for every $i\geq0$, the same argument
applied inductively to
$$
Y_i\longrightarrow X_i\longrightarrow X_{i+1}\longrightarrow0
$$
gives
$
F(X_i)\cong\cA(X_i,\varinjlim_{i\geq0}X_i)
$
for all $i\geq0$.
\end{Remark}

\medskip
The following proposition is a key step toward the next theorem. It
constructs a telescope presentation of each object $X\in\cA$ for
which
$
\Ext_{\cA}^{1}(-,1-f)|_{\mathcal S}
$
is a monomorphism, a property that will be essential in the
subsequent proof.

\begin{Prop}\label{A-cri}

Let $\cA$ be a locally finitely presented Grothendieck abelian
category, let $\mathfrak S$ be a set of finitely presented
generators, and put $\mathcal S=\Add\mathfrak S$. For every
$X\in\cA$, there is a short exact sequence
$$
\xymatrix{0\ar[r]&
\coprod_{i\ge 0}X_i \ar[r]^-{1-f} &
\coprod_{i\ge 0}X_i \ar[r]^-g &X\ar[r]&0}
$$
such that
$\Ext_{\cA}^1(-,1-f)|_{\mathcal S}$ is a monomorphism, where $f=(f_i)_{i\ge 0}:\coprod_{i\ge 0}X_i\to \coprod_{i\ge 0}X_i$ for some morphisms $f_i\colon X_i\to X_{i+1}$. In
particular, $X\cong\varinjlim_iX_i$.
\end{Prop}

\begin{proof}
Fix $X\in\cA$. Since $\cA(-,X)$ is left exact and sends coproducts
to products, Proposition~\ref{fp-F} yields a morphism
$
g\colon\coprod_{i\geq0}X_i\to X
$
and an exact sequence
$$
\xymatrixcolsep{18pt}
\xymatrix{
0\ar[r]&
\cA\left(-,\coprod_{i\geq0}X_i\right)|_{\mathcal S}
\ar[rr]^-{\cA(-,1-f)|_{\mathcal S}}
&&
\cA\left(-,\coprod_{i\geq0}X_i\right)|_{\mathcal S}
\ar[r]^-{\cA(-,g)|_{\mathcal S}}
&
\cA(-,X)|_{\mathcal S}\ar[r]&0.
}
$$
Since $\mathfrak S$ is a set of generators, the injectivity of
$\cA(S,1-f)$ for every $S\in\mathfrak S$ implies that $1-f$ is a
monomorphism. Let $c\colon\coprod_iX_i\to\varinjlim_iX_i$ be the
canonical morphism. Since $g\circ(1-f)=0$, there is a unique morphism
$\bar g\colon\varinjlim_iX_i\to X$ such that $g=\bar g\circ c$. The
standard telescope sequence is
$$
\xymatrix{0\ar[r]&\coprod_{i\ge0}X_i \ar[r]^-{1-f} &
\coprod_{i\ge0}X_i \ar[r]^-c &\varinjlim_{i\ge0}X_i\ar[r] &0.}
$$
Lemma~\ref{1-sh} gives the following short exact sequence after
evaluation at every $S\in\mathfrak S$. Since all three functors send
coproducts to products, it remains exact on $\mathcal S=\Add\mathfrak S$:
$$\xymatrixcolsep{12pt}
\xymatrix{
0\ar[r]&
\cA\left(-,\coprod_{i\geq0}X_i\right)|_{\mathcal S}
\ar[rr]^-{\cA(-,1-f)|_{\mathcal S}}
&&
\cA\left(-,\coprod_{i\geq0}X_i\right)|_{\mathcal S}
\ar[r]&
\cA(-,\varinjlim_{i\geq0}X_i)|_{\mathcal S}\ar[r]&0.
}
$$
For every $S\in\mathfrak S$, comparison with the preceding sequence
shows that $\cA(S,\bar g)$ is an isomorphism. Since $\mathfrak S$ is
a set of generators, $\bar g$ is an isomorphism. Hence
$X\cong\varinjlim_iX_i$, and the asserted short exact sequence
follows. Finally, for each $T\in\mathcal S$, the long exact sequence
obtained from $\cA(T,-)$ shows that the surjectivity of
$\cA(T,g)$ is equivalent to the injectivity of
$\Ext_\cA^1(T,1-f)$. Hence
$\Ext_\cA^1(-,1-f)|_{\mathcal S}$ is a monomorphism.
\end{proof}

The following theorem establishes both contravariant and covariant
representability for locally finitely presented Grothendieck abelian
categories.

\begin{Theo}\label{fp-Hom}

Let $\cA$ be a locally finitely presented Grothendieck abelian
category. Then the following statements hold.
\begin{enumerate}[$(1)$]
\item An additive functor
$F\colon\cA^{\op}\to\Ab$
is representable if and only if it is left exact and sends
coproducts to products. 
\item An additive functor
$G\colon\cA\to\Ab$ is representable if and only if it is left exact and preserves products. 
\end{enumerate}
            
\end{Theo}

\begin{proof}
Statement (2) follows from Theorem \ref{i-Hom}.
We only need to prove the sufficiency of Statement (1). Let $\mathfrak S$ be a set of finitely presented
    generators, and put $\mathcal S=\Add\mathfrak S$. Suppose that $F:\cA^{\rm op}\to \Ab$ is left exact and sends coproducts to products. By Proposition \ref{fp-F}, there exists a natural isomorphism $F\vert_{\mathcal S}\cong \cA(-,X)\vert_{\mathcal S}$ for some $X\in \cA.$ Given an object $Y\in \cA$, by Proposition \ref{A-cri}, we have a short exact sequence
$
\xymatrix{0\ar[r]&
\coprod_{i\ge 0}Y_i \ar[r]^-{1-f} &
\coprod_{i\ge 0}Y_i \ar[r]^-g &Y\ar[r]&0}
$
such that
$\Ext_{\cA}^1(-,1-f)|_{\mathcal S}$ is a monomorphism. In veiw of Remark \ref{i-cog}, we have $$F(\coprod_{i\ge 0}Y_{i})\cong \prod_{i\ge 0}F(Y_{i})\cong \prod_{i\ge 0}\cA(Y_i,X)\cong \cA(\coprod_{i\ge 0}Y_i,X).$$ Thus, we obtain a commutative diagram with exact rows $$\xymatrix{0\ar[r] &F(Y)\ar[r]^-{}&F(\coprod_{i\ge 0}Y_{i})  \ar[r]^-{F(1-f)}\ar[d]^{\cong} & F(\coprod_{i\ge 0}Y_{i})\ar[d]^{\cong}\\ 0 \ar[r]^-{} &\cA(Y,X)\ar[r]^-{}&\cA(\coprod_{i\ge 0}Y_{i},X)  \ar[r]^-{\cA(1-f,X)} & \cA(\coprod_{i\ge 0}Y_{i},X).
}$$
This induces an isomorphism $F(Y)\cong\cA(Y,X)$. These isomorphisms
are natural in $Y$, and therefore $F$ is representable.
\end{proof}

The preceding theorem yields adjoint-functor criteria in both
directions. The finitely presented generators also allow us to
characterize preservation of compact objects by a left adjoint
in terms of preservation of coproducts by its right adjoint.

\begin{Prop}
Let $\cA$ be a locally finitely presented Grothendieck abelian
category, and let $\cB$ be an abelian category. Then

\begin{enumerate}[$(1)$]

\item A covariant functor
$
F\colon\cA\to\cB
$
is right exact and preserves coproducts if and only if it admits a right adjoint
$
G\colon\cB\to\cA.
$
In this case, $G$ is left exact.
\item A covariant functor
$
F\colon\cA\to\cB
$
is left exact and preserves products if and only if it admits a left adjoint
$
G\colon\cB\to\cA.
$
In this case, $G$ is right exact.
\item Suppose additionally that $\cB$ admits arbitrary coproducts.
Let
$
F\colon\cA\rightleftarrows\cB\colon G
$
be an adjoint pair with $F\dashv G$. Then $F$ preserves compact
objects if and only if $G$ preserves coproducts.

\end{enumerate}

\end{Prop}

\begin{proof}
Statements $(1)$ and $(2)$ follow from Theorem~\ref{fp-Hom}
by the same arguments as in Propositions~\ref{ad-f}
and~\ref{dual-ad-f}, respectively.
For $(3)$, suppose first that $G$ preserves coproducts. If $C$ is
compact in $\cA$, then adjunction gives
$$
\cB\left(F(C),\coprod_iX_i\right)
\cong\cA\left(C,\coprod_iG(X_i)\right)
\cong\coprod_i\cB(F(C),X_i),
$$
so $F(C)$ is compact. Conversely, suppose that $F$ preserves compact objects. Let
$\mathfrak S$ be a set of finitely presented generators of $\cA$,
and let
$
\chi\colon\coprod_iG(X_i)\to G(\coprod_iX_i)
$
be the canonical morphism. For every $S\in\mathfrak S$,
compactness and adjunction identify $\cA(S,\chi)$ with the
canonical isomorphism
$$
\bigoplus_i\cB(F(S),X_i)
\xrightarrow{\sim}
\cB\left(F(S),\coprod_iX_i\right).
$$
Since $\mathfrak S$ is a generating set, $\chi$ is an isomorphism.
Thus $G$ preserves coproducts.
\end{proof}

\section{An Eilenberg-Watts approach to Auslander-Reiten dualities}

In this section, we use the preceding representability theorems to
extend Auslander--Reiten duality from module categories to abelian
categories. We use the exact character duality
functor
$
D=\Hom_{\mathbb Z}(-,\mathbb Q/\mathbb Z)
\colon\Ab\to\Ab^{\op}.
$
For an abelian group $M$, evaluation gives a canonical
monomorphism $\sigma_M\colon M\to D^2M$, defined by
$\sigma_M(m)(\varphi)=\varphi(m)$. We call $M$ \emph{reflexive}
if $\sigma_M$ is an isomorphism. An additive category $\sC$ is
called \emph{Hom-reflexive} if every abelian group $\sC(X,Y)$
is reflexive. We
write $\cP^c$ for the full subcategory of compact projective objects.

\begin{Prop}\label{Naka}
Let $\cA$ be a cocomplete abelian category with a
projective generator. Then there exists
a functor
$
\nu\colon\cP^c\to\cA
$
together with a binatural isomorphism
$$
\Psi_{P,X}\colon
\cA(X,\nu P)
\xrightarrow{\sim}
D\cA(P,X),
\qquad
P\in\cP^c,\ X\in\cA.
$$
Moreover, $\nu P$ is injective for every $P\in\cP^c$.
\end{Prop}

\begin{proof}
Fix $P\in\cP^c$. Then, the
functor
$
D\cA(P,-)\colon\cA^{\op}\to\Ab
$
is left exact. Moreover, since $P$ is compact, $D\cA(P,-)$ sends coproducts to products.
Thus, Theorem~\ref{p-Hom} yields an object $\nu P\in\cA$ and a
natural isomorphism
$$
\Psi_{P}\colon
\cA(-,\nu P)
\xrightarrow{\sim}
D\cA(P,-).
$$
Let $f\colon P\to Q$ be a morphism in $\cP^c$. Then, we have a natural transformation
$D\cA(f,-):
D\cA(P,-)\longrightarrow D\cA(Q,-).
$
Via $\Psi_{P}$ and $\Psi_{Q}$, the Yoneda lemma gives a unique
morphism
$
\nu f\colon\nu P\to\nu Q
$
such that
$
\Psi_{Q,X}\circ\cA(X,\nu f)
=
D\cA(f,X)\circ\Psi_{P,X}
$
for every $X\in\cA$. Uniqueness shows that
$
\nu(1_P)=1_{\nu P}
$
and
$
\nu(g\circ f)=\nu(g)\circ \nu(f).
$
Thus, $\nu$ is a functor, and the displayed identity shows that
$\Psi$ is binatural. Finally, $D\cA(P,-)$ is exact. Therefore,
$
\cA(-,\nu P)
$
is exact, and hence $\nu P$ is injective.
\end{proof}

\begin{Remark}\label{S-rep}
\begin{enumerate}[$(1)$]

\item Following the terminology introduced in~\cite{LL26}, we refer to the functor $\nu$ in Proposition~\ref{Naka} as the \emph{Nakayama functor}.

\item $\cP^c\subseteq\{X\in \cA\mid D\cA(X,-) \text{ is representable}\}$.

\end{enumerate}
 
\end{Remark}

Denote by $\cI_\nu$ the full subcategory of $\cA$ consisting of all
objects isomorphic to $\nu P$ for some $P\in\cP^c$. The following statement gives equivalent characterizations of the
subcategories $\cP^c$ and and when the Nakayama functor gives an equivalence
between $\cP^c$ and $\cI_\nu$.

\begin{Prop}\label{Na-eq}
Let $\cA$ be a cocomplete abelian category with a
projective generator. Then the following statements hold.

\begin{enumerate}[$(1)$]

\item
$
\cP^c
=
\{X\in\cA\mid D\cA(X,-)\text{ is representable}\}.
$

\item The following
statements are equivalent: 

\begin{enumerate}[$(i)$]

\item $\cP^c$ is Hom-reflexive.

\item $\nu\colon\cP^c\to\cI_\nu$ is an equivalence.

\end{enumerate}

\end{enumerate}
\end{Prop}

\begin{proof}
$(1)$ Let $X\in\cA$ and suppose that
$
D\cA(X,-)\cong\cA(-,Y)
$
for some $Y\in\cA$. For a family
$(X_\lambda)_{\lambda\in\Lambda}$, consider the canonical morphism
$
\sigma\colon
\coprod_{\lambda\in\Lambda}\cA(X,X_\lambda)
\longrightarrow
\cA\left(X,\coprod_{\lambda\in\Lambda}X_\lambda\right).
$
Then we have
$$
\begin{aligned}
D\cA\left(X,\coprod_{\lambda\in\Lambda}X_\lambda\right)
&\cong
\cA\left(\coprod_{\lambda\in\Lambda}X_\lambda,Y\right)\\
&\cong
\prod_{\lambda\in\Lambda}\cA(X_\lambda,Y)\\
&\cong
\prod_{\lambda\in\Lambda}D\cA(X,X_\lambda)\cong
D\left(\coprod_{\lambda\in\Lambda}\cA(X,X_\lambda)\right).
\end{aligned}
$$
Thus, $D\sigma$ is an isomorphism. This implies that $\sigma$ is
an isomorphism, and hence $X$ is compact. Moreover, $D\cA(X,-)$ is left exact, since it is representable.
Since the functor
$
D
$
is exact and reflects exactness, $\cA(X,-)$ is right
exact. So, $\cA(X,-)$ is exact, and hence
$X$ is projective. Therefore, $X\in\cP^c$. Conversely, if $X\in\cP^c$, then $D\cA(X,-)$ is representable by
Remark~\ref{S-rep}(2). 

$(2)$ Suppose that $\cP^c$ is Hom-reflexive. By definition, $\nu\colon\cP^c\to\cI_\nu$ is dense. For $P_1,P_2\in\cP^c$, the defining isomorphism of $\nu$
and Hom-reflexivity yield isomorphisms
$$
\cA(P_1,P_2)
\cong
D^2\cA(P_1,P_2)
\cong
D\cA(P_2,\nu P_1)\cong
\cA(\nu P_1,\nu P_2).
$$ Hence,
$\nu$ is fully faithful and therefore an equivalence. Consequently, assume that $\nu\colon\cP^c\to\cI_\nu$ is an equivalence. Then, we have
$$
\cA(P_1,P_2)\cong
\cA(\nu P_1,\nu P_2)\cong
D\cA(P_2,\nu P_1)
\cong
D^2\cA(P_1,P_2)
$$ for any $P_1,P_2\in\cP^c$. So, $\cP^c$ is Hom-reflexive.
\end{proof}

Recall that $\underline{\cA}=\cA/\cP$ and
$\overline{\cA}=\cA/\cI$ denote the projectively and injectively
stable categories, respectively. Let
$\delta\colon P_1\xrightarrow{d_1}P_0\to M\to0$ be a projective
presentation with $P_0,P_1\in\cP^c$. We define
$\tau_\delta M$ by the exact sequence
$$
0\longrightarrow\tau_\delta M\longrightarrow
\nu P_1\xrightarrow{\nu d_1}\nu P_0.
$$
The following Auslander--Reiten formulas are immediate from
\cite[Theorem~2.3.3]{LL26}; compare \cite[(1.1), (1.2)]{HKra1}.

\begin{Theo}\label{AR-formu}
Let $\cA$ be a cocomplete abelian category with a projective
generator. Let
$
\delta\colon
P_1\xrightarrow{d_1}P_0\xrightarrow{d_0}M\longrightarrow0
$
be a projective presentation with $P_0,P_1\in\cP^c$.
Then there is a natural isomorphism
$$
D\underline{\cA}(M,-)
\cong
\Ext_{\cA}^1(-,\tau_\delta M).
$$
If $\cA$ also has enough injective objects, then there is a
natural isomorphism
$$
\overline{\cA}(-,\tau_\delta M)
\cong
D\Ext_{\cA}^1(M,-).
$$
\end{Theo}

\begin{Cor}

Let $\cA$ be a locally finitely presented Grothendieck abelian category. Let
$
\delta\colon
P_1\xrightarrow{d_1}P_0\xrightarrow{d_0}M\longrightarrow0
$
be a projective presentation with $P_0,P_1\in\cP^c$. Then there exist natural isomorphisms $$D\hspace{0.5pt}\underline{\cA}(M,-)\cong {\rm Ext}_{\hspace{.8pt}\cA\hspace{-.8pt}}^1(-, \tau_{_\delta\hspace{-.8pt}}M) \quad\text{ and }\quad \overline{\cA}(-, \tau_{_\delta\hspace{-.8pt}}M)\cong D\hspace{0.05em}{\rm Ext}^1_{\hspace{.8pt}\cA\hspace{-.8pt}}(M, -).$$ 
    
\end{Cor}

The Nakayama functor constructed above extends to bounded
complexes and yields the following derived duality and existence of almost split triangles, by
\cite[Proposition~5.7 and Theorem~5.8]{LN-tri}.

\begin{Theo}\label{derived-Naka}
Let $\cA$ be a cocomplete abelian category with a projective
generator. Then the following statements hold.

\begin{enumerate}[$(1)$]

\item The Nakayama functor induces a triangle functor
$
\nu^b\colon K^b(\cP^c)\to K^b(\cI_\nu),
$
which is an equivalence if and only if $\cP^c$ is Hom-reflexive.

\item There are binatural isomorphisms
$$
D\Hom_{D(\cA)}(P^\bullet,X^\bullet)
\cong
\Hom_{D(\cA)}(X^\bullet,\nu^bP^\bullet)
$$
for $P^\bullet\in K^b(\cP^c)$ and $X^\bullet\in D(\cA)$.

\item If $P^\bullet$ and $\nu^bP^\bullet$ have local
endomorphism rings, then there is an almost split triangle
$
\nu^bP^\bullet[-1]\longrightarrow
E^\bullet\longrightarrow
P^\bullet\longrightarrow
\nu^bP^\bullet
$
in $D^b(\cA)$, which is also almost split in $D(\cA)$.

\end{enumerate}
\end{Theo}

\section*{AI use disclosure}

During the preparation of this work, the authors used OpenAI's Codex
to assist in checking revisions to the manuscript, primarily by
reviewing and refining the language of text written by the authors.
The authors independently assessed the mathematical content, reviewed
all suggested revisions as needed, and take full responsibility for
the content of the published article.


\begin{thebibliography}{1}

\bibitem{LoAc}
Ji{\v r}{\'\i} Ad{\'a}mek and Ji{\v r}{\'\i} Rosick{\'y}.
\newblock {\em Locally Presentable and Accessible Categories},
volume~189 of {\em London Mathematical Society Lecture Note Series}.
\newblock Cambridge University Press, 1994.

\bibitem{AF}
Frank W. Anderson and Kent R. Fuller.
\newblock {\em Rings and Categories of Modules}, volume~13 of
{\em Graduate Texts in Mathematics}.
\newblock Springer, second edition, 1992.

\bibitem{au-co}
Maurice Auslander.
\newblock Coherent functors.
\newblock In {\em Proceedings of the Conference on Categorical
Algebra: La Jolla 1965}, pages 189--231. Springer, 1966.

\bibitem{ES-Q}
Sergio Estrada and Manuel Saor{\'\i}n.
\newblock Locally finitely presented categories with no flat objects.
\newblock {\em Forum Mathematicum}, 27(1):269--301, 2015.

\bibitem{FSS-EW}
J{\"u}rgen Fuchs, Gregor Schaumann, and Christoph Schweigert.
\newblock Eilenberg--Watts calculus for finite categories and a
bimodule Radford $S^4$ theorem.
\newblock {\em Transactions of the American Mathematical Society},
373(1):1--40, 2020.

\bibitem{FSS-module-EW}
J{\"u}rgen Fuchs, Gregor Schaumann, and Christoph Schweigert.
\newblock Module Eilenberg--Watts calculus.
\newblock In {\em Hopf Algebras, Tensor Categories and Related Topics},
volume~771 of {\em Contemporary Mathematics}, pages 117--136.
American Mathematical Society, 2021.

\bibitem{RH-A}
Robin Hartshorne.
\newblock {\em Algebraic Geometry}, volume~52 of
{\em Graduate Texts in Mathematics}.
\newblock Springer-Verlag, New York, 1977.

\bibitem{Hovey-EW}
Mark Hovey.
\newblock Brown representability and the Eilenberg--Watts theorem in
homotopical algebra.
\newblock {\em Proceedings of the American Mathematical Society},
143(5):2269--2279, 2015.

\bibitem{KMSP}
Masaki Kashiwara and Pierre Schapira.
\newblock {\em Categories and Sheaves}.
\newblock Springer, 2006.

\bibitem{HKBC}
Henning Krause.
\newblock A Brown representability theorem via coherent functors.
\newblock {\em Topology}, 41(4):853--861, 2002.

\bibitem{HKra1}
Henning Krause.
\newblock Auslander--{R}eiten duality for {G}rothendieck abelian categories.
\newblock {\em Transactions of the American Mathematical Society}, 371(4):2455--2472, 2019.

\bibitem{HKHK}
Henning Krause.
\newblock {\em Homological Theory of Representations}, volume~195.
\newblock Cambridge University Press, 2021.

\bibitem{LL26}
Zetao Lin and Shiping Liu.
\newblock Auslander--Reiten theory via Nakayama duality in abelian
categories.
\newblock arXiv:2512.19296, 2025.

\bibitem{LN-tri}
Shiping Liu and Hongwei Niu.
\newblock Almost split sequences in tri-exact categories.
\newblock {\em Journal of Pure and Applied Algebra},
226(11):107092, 2022.

\bibitem{MB-Ca}
Barry Mitchell.
\newblock {\em Theory of Categories}, volume~17.
\newblock Academic Press, 1965.

\bibitem{NA-GB}
Amnon Neeman.
\newblock The Grothendieck duality theorem via Bousfield’s techniques and Brown
representability.
\newblock {\em Journal of the American Mathematical Society}, 9(1):205--236, 1996.

\bibitem{NA-BD}
Amnon Neeman.
\newblock Brown representability for the dual.
\newblock {\em Inventiones Mathematicae}, 133(1):97--105, 1998.

\bibitem{NA-tri}
Amnon Neeman.
\newblock {\em Triangulated categories}.
\newblock Number 148. Princeton University Press, 2001.

\bibitem{NA-R}
Amnon Neeman.
\newblock Brown representability follows from {R}osick\'y's theorem.
\newblock {\em Journal of Topology}, 2(2):262--276, 2009.

\bibitem{Nyman-EW}
Adam Nyman.
\newblock The Eilenberg--Watts theorem over schemes.
\newblock {\em Journal of Pure and Applied Algebra},
214(11):1922--1954, 2010.

\bibitem{RJ-ho}
Joseph J. Rotman.
\newblock {\em An Introduction to Homological Algebra}, volume~85 of
{\em Pure and Applied Mathematics}.
\newblock Academic Press, Inc., New York--London, 1979.

\end{thebibliography}
\end{document}